\documentclass[leqno, 11pt, a4paper]{amsart}

\newlength{\alphabet}
\usepackage{geometry}
\usepackage{multicol}

\usepackage{preamble}

\usepackage{graphicx}
\usepackage{datetime}

\usepackage[backend=biber,style=alphabetic,maxbibnames=99]{biblatex}

\DefineBibliographyStrings{english}{
  backrefpage={},
  backrefpages={}
}

\usepackage{xpatch}
\DeclareFieldFormat{backrefparens}{\addperiod{#1}}
\xpatchbibmacro{pageref}{parens}{backrefparens}{}{}

\DeclareFieldFormat{postnote}{#1}

\bibliography{sources}

\begin{document}

\title{A $K$-theoretic proof of the telescope conjecture at height one}

\author[Anish Chedalavada]{Anish Chedalavada}

\date{\today}

\makeatletter
\patchcmd{\@setaddresses}{\indent}{\noindent}{}{}
\makeatother

\address{Anish Chedalavada, Mathematics M\"{u}nster, Einsteinstrasse 62,
48149 M\"{u}nster, Germany}
\email{anish.chedalavada@uni-muenster.de}
\urladdr{https://femme-etale.github.io}

\begin{abstract}
  The failure of the telescope conjecture at heights $\geq 2$ can be witnessed by the failure of $T(n)$-local $K$-theory of $\bb{S}_{T(n-1)}$ to satisfy ``\'etale hyperdescent''. In this note, we observe that the telescope conjecture holds at height $1$ precisely \emph{because} the $T(1)$-local $K$-theory of $\bb{Q}_{p}$ satisfies \'etale hyperdescent. At odd primes, we also show that the Lichtenbaum-Quillen property for $K(\bb{Q}_{p})$ implies the well-known fact that $\pi_{\ast}\bb{S}_{T(1)}$ is a summand of $\pi_{\ast}\bb{S}_{\widehat{p}}$ in positive degrees.
\end{abstract}

\maketitle

\setcounter{tocdepth}{1}
\tableofcontents

\section{Introduction}

Ravenel's \emph{telescope conjecture} in chromatic homotopy theory asks whether the following Bousfield localizations of $\Sp$ coincide:
\begin{enumerate}
\item $\mdef{L_{T(n)}}\colon \Sp \to \Sp$, the localization with respect to any object of the form $v^{-1}X$ for $X$ a finite type $n$ spectrum with a $v_{n}$-self map $v$.
\item $\mdef{L_{K(n)}} \colon \Sp \to \Sp$, the localization with respect to the homology theory $K(n)$.
\end{enumerate}

It is now classical that the telescope conjecture holds at $n = 1$ and at all primes. At $p = 2$ this is due to Mahowald \cite{Mahowald1981}, and at odd primes this is due to Miller \cite{Miller1981}. Both approaches proceed by understanding enough of the homotopy of $v^{-1}X$ to deduce that it is already $K(1)$-local, and hence that the objects of $\Sp_{T(1)}$ are themselves $K(1)$-local.

In this note, we record a different proof of this fact.

\begin{thmalph}\label{thmalph:telescope}
  The height $1$ telescope conjecture holds at all primes.
\end{thmalph}

Our methods are inspired by the recent seminal work of \cite{burklund2023ktheoreticcounterexamplesravenelstelescope} shows that the telescope conjecture fails for $n \geq 2$ at all primes. Let us very quickly summarize their key observations.

\begin{recollection*}
  There is a commutative algebra object $\bb{S}_{K(n)}[\omega^{(n)}_{p^{\infty}}] \in \CAlg(\Sp_{K(n)})$ which is a filtered colimit of Galois extensions of $\bb{S}_{K(n)}$, and whose Galois group is given by $\bb{Z}_{p}^{\times}$. A consequence of the main result of \cite{BenMoshe2024} is that the assembly map
  \[
    L_{K(n+1)}K(\bb{S}_{K(n)}) \to L_{K(n+1)}K(\bb{S}_{K(n)}[\omega_{p^{\infty}}^{(n)}])^{h\bb{Z}_{p}^{\times}}
  \] is an equivalence of $K(n)$-local commutative algebras. In particular, we learn that $K(n+1)$-local algebraic $K$-theory satisfies ``Galois hyperdescent'' along this extension. The main result of \cite{burklund2023ktheoreticcounterexamplesravenelstelescope} shows that the same result fails if one only considers $T(n+1)$-localized algebraic $K$-theory when $n \geq 1$, and from this they deduce that $L_{T(n=1)} \neq L_{K(n+1)}$ for $n \geq 1$.
\end{recollection*}

The constructions above can still be carried out at $n = 0$, where the commutative algebra object $\bb{S}_{K(n)}[\omega^{(n)}_{p^{\infty}}]$ is identified with the maximal cyclotomic extension $\bb{Q}^{\mm{cyc}}/\bb{Q}$. The fact that the telescope conjecture holds at height $1$ \emph{a fortiori} implies that the $T(1)$-local assembly map \emph{is} an equivalence, and hence that $K$-theory satisfies hyperdescent along the maximal cyclotomic extension of $\bb{Q}$. More still is true, however. 

\begin{theorem*} Let $k$ be a field of finite virtual cohomological dimension. Then $L_{T(1)}K(-)$ satisfies hyperdescent along ind-Galois extensions of $k$.
\end{theorem*}

The above is first demonstrated by Thomason \cite{Thomason1985}, although vast generalizations are now known owing to Rost-Voevodsky's resolution of the norm-residue isomorphism theorem. Moreover, this fact does \emph{not} rely on the validity of the telescope conjecture at height $1$. As such, it is natural to ask whether Galois hyperdescent for the algebraic $K$-theory of $\bb{Q}$ already implies the telescope conjecture at height $1$.

We demonstrate this in two steps: by first showing that $L_{T(1)}K(\bb{Q}_{p})$ is already $K(1)$-local using Galois hyperdescent, and then showing that $\bb{S}_{T(1)}$ has the same Bousfield class as $L_{T(1)}K(\bb{Q}_{p})$. More specifically, we show that at odd primes $\bb{S}_{T(1)}$ is a retract of $\Sigma^{-1}L_{T(1)}K(\bb{Q}_{p})$, while at $p=2$ the former is in the limit-closure of the thick tensor-ideal generated by the latter. To establish both claims, we make use of Clausen's ``$p$-adic $J$-homomorphism''
\[J_{\bb{Q}_{p}}\colon K(\bb{Q}_{p}) \to \mm{Pic}(\bb{S}_{\widehat{p}})\] constructed in \cite{clausen2025dualitylinearizationpadiclie} composed with Rezk's logarithmic operation \[\log_{T(1)}\colon L_{T(1)}\mm{gl}_{1}(\bb{S}_{\widehat{p}})\to \bb{S}_{T(1)}\] constructed in \cite{Rezk2006}. Both are reviewed in \hyperref[sec:prelims]{Section~\ref*{sec:prelims}}, and we only require basic features of each. Almost all of the analysis needed here is already contained in \cite{clausen2012padicjhomomorphismsproductformula}, where one may also find a partial computation of the image of $J_{\bb{Q}_{p}}$ on homotopy.

\begin{remark*}
  The fact that $L_{T(1)}K(\bb{Q}_{p})$ admits $\Sigma \bb{S}_{T(1)}$ as a retract is also a consequence of \cite[Theorem D]{Hesselholt2003}.
\end{remark*}

Another feature which is unique to the height $1$ setting is the fact that the map $\bb{S}_{\widehat{p}} \to \bb{S}_{T(1)}$ induces a split surjection on homotopy in positive degrees. This is a consequence of Adams' work on the $J$-homomorphism \cite{Adams1966}. At odd primes, we deduce this statement as a consequence of the \emph{Lichtenbaum-Quillen} property for algebraic $K$-theory, discussed in \autoref{thm:lq}. 

\begin{thmalph}\label{thmalph:surj}
  At odd primes, the unit map $\bb{S}_{\widehat{p}} \to L_{T(1)}\bb{S}$ induces a retraction on homotopy in nonnegative degrees.
\end{thmalph}

 Note that one can also identify the positive homotopy groups of the latter with the image of the $J$-homomorphism $\pi_{\ast}U \to \pi_{\ast}\mm{gl}_{1}(\bb{S}_{\widehat{p}})$ at odd primes (one replaces $U$ with $O$ at the prime $2$). We believe that this fact should admit another proof via the product formula discussed in \cite{clausen2012padicjhomomorphismsproductformula}, which itself admits a purely abstract formulation as in \cite[\S 11]{clausen2025dualitylinearizationpadiclie}. We have not attempted to find such a proof here.

Although the arguments here are short, they are built on the fairly expensive edifice of modern algebraic $K$-theory. We view their role as having less to do with giving a simple proof of a classical theorem, and more to do with deepening the relationship between hyperdescent and chromatic localization. 

\subsection{Acknowledgements} We thank Maxime Ramzi for a thorough reading and for encouraging the author to write up the argument here. The author is funded by Germany’s Excellence Strategy EXC 2044 390685587,
Mathematics Münster: Dynamics-Geometry-Structure. No LLM assistance was used in the preparation of this paper. 

\section{Preliminaries}\label{sec:prelims}

\subsection{The \texorpdfstring{$p$}{p}-adic \texorpdfstring{$J$}{J}-homomorphism} We first recall the construction of the $p$-adic $J$-homomorphism, following \cite[\S 11]{clausen2025dualitylinearizationpadiclie}. A thorough discussion will unfortunately take us too far afield, so we recall just enough of the construction for the purposes of this note. The following results are due to \cite[\S 7]{clausen2025dualitylinearizationpadiclie}.

\begin{recollection}\label{rec:etale+sheaves} Fix any prime $p > 0$. Let $\mm{Vect}_{\bb{Q}_{p}}$ denote the additive category of finite-dimensional $\bb{Q}_{p}$-vector spaces. In \cite[\S 7, \S 11]{clausen2025dualitylinearizationpadiclie}, Clausen constructs a lax-symmetric monoidal functor.
  \[
    \Shv(B^{2}-)\colon \mm{Span}(\mm{Vect}_{\bb{Q}_{p}}) \to \Mod_{\Sp_{\widehat{p}}}(\PrL)
  \] given by the assignment
  \[
    V \mapsto \Shv_{\et}(B^{2}V; \Sp_{\widehat{p}})
  \] where $B^{2}V \in \Cond$ is the condensed anima obtained by the $2$-fold delooping of $V \in \Cond(\Ab)$. The assignment $\Shv(B^{2}-)$ is a \emph{6-functor formalism} in the language of \cite{heyer20246functorformalismssmoothrepresentations}, and we follow the notational conventions of \emph{loc.\ cit.} for the associated functors in question.
\end{recollection}

The following is \cite[Theorem 11.8, Lemma 11.16, Theorem 11.23]{clausen2025dualitylinearizationpadiclie}.

\begin{theorem}\label{thm:lift+to+pic}
  The functor
    \[
    \Shv(B^{2}-)\colon \mm{Span}(\mm{Vect}_{\bb{Q}_{p}}) \to \Mod_{\Sp_{\widehat{p}}}(\PrL)
  \] is symmetric monoidal, and sends every morphism to an equivalence. In particular, it admits a lift to $\Pic(\Mod_{\Sp_{\widehat{p}}}(\PrL))$. 
\end{theorem}

Using this, the author obtains a construction of the \emph{$p$-adic $J$-homomorphism} introduced in \cite{clausen2012padicjhomomorphismsproductformula}.  First, recall from Quillen's $Q$-construction for exact categories $\cc{E}$ that there is always a functor $K(\cc{E}) \to \Omega|\mm{Span}(\cc{E})|$. Second, note that
  \[
    \Omega\Pic(\Mod_{\Sp_{\widehat{p}}}(\PrL)) \simeq \Pic(\Sp_{\widehat{p}}) \simeq \Pic(\bb{S}_{p})
  \] where the latter equivalence is induced from the inclusion $\Perf_{\bb{S}_{p}} \hookrightarrow \Sp_{\widehat{p}}$, see for example \cite[Lemma 13.16]{clausen2025dualitylinearizationpadiclie}.

\begin{definition}\label{def:p+adic+J}
  The \tdef{p-adic $J$-homomorphism} is the composite
  \[
    \mdef{J_{\bb{Q}_{p}}}\colon K(\bb{Q}_{p}) \to \Omega|\mm{Span}(\mm{Vect}_{\bb{Q}_{p}})| \to \Pic(\Sp_{\widehat{p}}) \simeq \Pic(\bb{S}_{p})
    \] where the first map is discussed in the previous paragraph, and the second is obtained by applying $\Omega$ to the lift of $\Shv(B^{2}-)$ from \autoref{thm:lift+to+pic}. 
  \end{definition}

    For any $V \in \pi_{0}K(\bb{Q}_{p})$, the object $J_{\bb{Q}_{p}}([V]) \in \Pic(\Sp_{\widehat{p}})$ is given by
    \[
      J_{\bb{Q}_{p}}(V) \simeq f_{!}f^{\ast}\bb{S}_{p} \in \Shv_{\et}(\ast; \Sp_{\widehat{p}})
    \] where $f\colon B^{2}V \to \ast$ is the terminal projection. In \cite[Lemma 11.6]{clausen2012padicjhomomorphismsproductformula}, it is shown that $J_{\bb{Q}_{p}}(V)$ also admits the following expression.

  \begin{lemma}
    There is an identification
     \[
      J_{\bb{Q}_{p}}(V) \simeq e^{\ast}\pi^{!}\bb{S}_{p} \in \Shv_{\et}(\ast; \Sp_{\widehat{p}})
      \] where $e\colon \ast \to BV$ is the basepoint and $\pi\colon BV \to \ast$ is the terminal projection.
    \end{lemma}

    \begin{notation}
    We write $\mdef{\bb{S}_{p}^{V}}$ to denote the object $J_{\bb{Q}_{p}}(V)$ above. One should think of $\bb{S}_{p}^{V}$ as the ``Thom spectrum'' associated to the $p$-adic vector bundle $V$ over the point.  
    \end{notation}
    
    Let us turn to the basic computation needed for our purposes here. The following lemma is first recorded in \cite[Lemma 3.2]{clausen2012padicjhomomorphismsproductformula}. We explain how to extract the same from \cite{clausen2025dualitylinearizationpadiclie}.

\begin{lemma}\label{lem:dustin+good+map}
  The map \[\pi_{1}J_{\bb{Q}_{p}}\colon \pi_{1}K(\bb{Q}_{p}) \to \pi_{1}\Pic(\bb{S}_{p})\] is identified with the map $\bb{Q}_{p}^{\times} \to \bb{Z}_{p}^{\times}$ which restricts to the identity on $\bb{Z}_{p}^{\times} \subseteq \bb{Q}_{p}^{\times}$ and sends $p \mapsto 1$.
\end{lemma}
\begin{proof}
  Consider the composite
  \begin{equation}\label{eq:symbol}
    B\bb{Q}_{p}^{\times} \hookrightarrow \mm{Vect}_{\bb{Q}_{p}} \simeq \End_{\mm{Span}(\mm{Vect}_{\bb{Q}_{p}})}(\ast) \xrightarrow{J_{\bb{Q_{p}}}}\Sp_{\widehat{p}}
  \end{equation} where the first map includes the connected component $\bb{Q}_{p} \in \mm{Vect}_{\bb{Q}_{p}}^{\simeq}$. In \cite[Proposition 10.16]{clausen2025dualitylinearizationpadiclie} it is shown that
  \[
    \bb{S}_{p}^{\bb{Q}_{p}}\hatotimes \bb{Z}_{p} \simeq \bb{Z}_{p}[1] \in \cc{D}(\bb{Z})_{\widehat{p}}
  \]
  and moreover that the composition of \eqref{eq:symbol} with the base-change $\Sp_{p} \to \cc{D}(\bb{Z})_{\widehat{p}}$ as in the following diagram
  \[
    B\bb{Q}_{p}^{\times} \to B\mm{Aut}(\bb{S}_{p}^{V}\hatotimes \bb{Z}_{p}) \simeq B\mm{Aut}(\bb{S}_{p}^{V}\otimes \bb{Z}_{p}) \simeq B\mm{Aut}(\bb{Z}_{p}[1]) \simeq B\bb{Z}_{p}^{\times}
  \] is exactly the map from $B\bb{Q}_{p}^{\times} \to B\bb{Z}_{p}^{\times}$ which upon passage to $\pi_{1}$ induces the identity on $\bb{Z}_{p}^{\times} \subseteq \bb{Q}_{p}^{\times}$ and sends $p \mapsto 1$. As the induced map $\pi_{1}\Pic(\bb{S}_{p}) \to \pi_{1}\Pic(\bb{Z}_{p})$ is the identity, we conclude.
\end{proof}

\subsection{The Rezk logarithm} The following construction may be found in \cite{Bousfield2000}.

\begin{recollection}
  The \tdef{first Bousfield--Kuhn functor} is an assignment \[\mdef{\Phi_{1}} \colon \An_{\ast} \to \Sp_{T(1)}\] such that the composite
  \[
    \Sp \xrightarrow{\Omega^{\infty}} \An_{\ast} \xrightarrow{\Phi_{n}} \Sp_{T(1)}
    \] is identified with the localization $L_{T(1)}$.
  \end{recollection}

We now recall the main construction of \cite{Rezk2006}.

\begin{definition}
  The \tdef{height 1 Rezk logarithm} is the composite map of spectra
  \[\mm{log}_{T(1)}\colon \mm{gl}_{1}(R) \to L_{T(1)}\mm{gl}_{1}(R) \to L_{T(1)}R\]
  where the first map is $T(1)$-localization and the second map is obtained by applying $\Phi_{1}$ to the map $\mm{GL}_{1}(R) \to \Omega^{\infty}R$ of spaces. The logarithm is natural in the $\bb{E}_{\infty}$ ring $R$.
\end{definition}

The main computation required for our purposes is furnished by \cite[Theorem 1.9]{Rezk2006}, which yields the following particular consequence.

\begin{lemma}\label{lem:rezk+surj}
  The logarithm $\log_{T(1)}\colon \mm{gl}_{1}(KU_{\widehat{p}}) \to KU_{\widehat{p}}$ induces the map
  \[
    \frac{1}{p}\log(x^{p-1}) \colon \bb{Z}_{p}^{\times} \to \bb{Z}_{p}
    \] upon passage to $\pi_{0}$. 
  \end{lemma}

  Recall that the $p$-adic logarithm has image $p\bb{Z}_{p}$ at odd primes and image $4\bb{Z}_{2}$ at $p = 2$.
  
  \begin{corollary}\label{cor:log+hits+unit}
    The image of $\log_{T(1)}\colon \pi_{0}\mm{gl}_{1}(\bb{S}_{T(1)}) \to \pi_{0}\bb{S}_{T(1)}$ contains a unit at odd primes.
  \end{corollary}
  \begin{proof}
    Note first that $\bb{Z}_{p}^{\times}$ is a summand of $\pi_{0}(\bb{S}_{T(1)})^{\times}$ by evaluating the map of $\bb{E}_{\infty}$-rings $\bb{S}_{p} \to \bb{S}_{T(1)} \to KU_{\widehat{p}}$ on $\pi_{0}(-)^{\times}$. By the naturality of the logarithm and \autoref{lem:rezk+surj}, we have that the composite
    \[\bb{Z}_{p}^{\times} \xrightarrow{\log_{T(1)}} \pi_{0}\bb{S}_{T(1)} \to \pi_{0}KU_{\widehat{p}}\]
      is surjective at odd primes and hence its image in $KU_{\widehat{p}}$ contains a unit. Let $u \in \bb{Z}_{p}^{\times}$ be any element such that $\log_{T(1)}(u) \in \pi_{0}\bb{S}_{T(1)}$ is sent to a unit in $KU_{\widehat{p}}$. Since the map $\pi_{0}\bb{S}_{T(1)} \to \pi_{0}KU_{\widehat{p}}$ is surjective, $\log_{T(1)}(u) \in \pi_{0}\bb{S}_{T(1)}$ must itself be a unit by \autoref{lem:henselian}.
  \end{proof}

  We conclude with the following basic fact, used in the proof of the previous lemma.

  \begin{lemma}\label{lem:henselian}
    Let  $u\in \pi_{0}\bb{S}_{T(1)}$ such that the image of $u$ under the map $\pi_{0}\bb{S}_{T(1)} \to KU_{\widehat{p}}$ is a unit. Then $u$ is itself a unit.
  \end{lemma}
  \begin{proof}
    It suffices to show that the cofiber of $u$ is trivial, whence multiplication by $u$ is an isomorphism of $\bb{S}_{T(1)}$. By $T(1)$-locality, it in fact suffices to show that $\bb{S}_{T(1)}/(u,p) \simeq 0$. However, $\bb{S}_{T(1)}/(u,p) \otimes KU_{\widehat{p}} \simeq 0$, since $u$ is sent to a unit under the map $\pi_{0}\bb{S}_{T(1)} \to KU_{\widehat{p}}$. Since tensoring with $KU_{\widehat{p}}$ is conservative on the thick subcategory generated by $\bb{S}_{T(1)}/p$ by the nilpotence theorem, it follows that $\bb{S}_{T(1)}/(u,p)$ is itself trivial.
  \end{proof}

  \section{The Bousfield class of \texorpdfstring{$K(\bb{Q}_{p})$}{K(Q_p)}} In this section we use the analysis of the previous section to demonstrate that $\bb{S}_{T(1)}$ is in the thick tensor-ideal generated by $L_{T(1)}K(\bb{Q}_{p})$. 

  \subsection{The case of an odd prime} In this section, we show that $\bb{S}_{T(1)}$ is a summand of $\Sigma^{-1}L_{T(1)}K(\bb{Q}_{p})$.

    \begin{observation}
    Recall that the $p$-adic $J$-homomorphism from \autoref{def:p+adic+J}. After looping once, one obtains a composite map
    \[
      \Omega K(\bb{Q}_{p}) \to \mm{GL}_{1}(\bb{S}_{p}) \to \bb{S}_{p}
    \] to which we may apply the height 1 Bousfield-Kuhn functor $\Phi_{1}$ to obtain a map
    \[
      \mdef{\theta}\colon \Sigma^{-1}L_{T(1)}K(\bb{Q}_{p}) \to L_{T(1)}\mm{gl}_{1}(\bb{S}_{p}) \to \bb{S}_{T(1)}.
    \] 
  \end{observation}

  \begin{lemma}\label{lem:odd+split}
    The image of the map
    \[\pi_{0}\theta\colon \pi_{1}L_{T(1)}K(\bb{Q}_{p}) \to \pi_{0}\bb{S}_{T(1)}\] contains a unit at odd primes.
  \end{lemma}
  \begin{proof}
    Consider the following diagram
    \[\begin{tikzcd}[ampersand replacement=\&]
	{B^{\infty}\Omega K(\bb{Q}_p)} \& {\mm{gl}_{1}(\bb{S}_p)} \& \\
	{\Sigma^{-1} L_{T(1)}K(\bb{Q}_p)} \& {L_{T(1)}\mm{gl}_{1}(\bb{S}_p)} \& {\bb{S}_{T(1)}}
	\arrow["{B^{\infty}\Omega J_{\bb{Q}_{p}}}", from=1-1, to=1-2]
	\arrow["{L_{T(1)}}"', from=1-1, to=2-1]
	\arrow["{L_{T(1)}}", from=1-2, to=2-2]
	\arrow["{\log_{T(1)}}", from=1-2, to=2-3]
	\arrow[from=2-1, to=2-2]
	\arrow[from=2-2, to=2-3]
\end{tikzcd}\]
where the square commutes (by using the Bousfield-Kuhn functor), and the bottom map is identified with $\theta$. Upon passage to $\pi_{0}$, we note that the image of the upper composite $B^{\infty}\Omega K(\bb{Q}_{p}) \to \mm{gl}_{1}(\bb{S}_{p}) \to \bb{S}_{T(1)}$ is given by the map
\[
  \bb{Q}_{p}^{\times} \to \bb{Z}^{\times}_{p} \to \pi_{0}\bb{S}_{T(1)}
  \] where the first map can be identified using \autoref{lem:dustin+good+map} and is in particular surjective, and the second map has image containing a unit by \autoref{cor:log+hits+unit}. It follows that $\pi_{0}\theta$ must have image containing a unit as well. 
  \end{proof}

  \begin{corollary}\label{cor:retract}
    $\bb{S}_{T(1)}$ is a retract of $\Sigma^{-1}L_{T(1)}K(\bb{Q}_{p})$ in $\Sp_{T(1)}$ at odd primes.
  \end{corollary}
  \begin{proof}
    Let $u' \in \pi_{1}L_{T(1)}K(\bb{Q}_{p})$ be a class such that $\pi_{0}\theta(u') \eqcolon u$ is a unit in $\pi_{0}\bb{S}_{T(1)}$. Then we may split $\theta$ via
    \[
      \bb{S}_{T(1)} \xrightarrow{u^{-1}} \bb{S}_{T(1)} \xrightarrow{u'} \Sigma^{-1}L_{T(1)}K(\bb{Q}_{p}) \xrightarrow{\theta} \bb{S}_{T(1)}
      \] noting that everything in sight is $\bb{S}_{T(1)}$-linear and hence $\theta(u'u^{-1}) = \theta(u')u^{-1} = 1$.
    \end{proof}

    \subsection{The case \texorpdfstring{$p=2$}{p=2}}  At $p = 2$ the map $\Sigma^{-1}L_{T(1)}K(\bb{Q}_{2}) \to \bb{S}_{T(1)}$ from the previous section fails to contain a unit. This ultimately means we will require much more input, and the methods we employ will offer a quick tour of many significant advances of modern homotopy theory. Let us first record the following nilpotence theorem.

    \begin{theorem}\label{thm:nilpotence}
      Let $R \in \Alg_{\bb{E}_{2}}(L_{n}^{f}\Sp)$ be an $\bb{E}_{2}$-algebra for some $n < \infty$. Suppose that there exists $M \in \Mod_{R}$ equipped with a map $M \to R$ whose image on $\pi_{0}$ contains the element $2 \in \pi_{0}R$. Then the thick tensor-ideal generated by $M$ in $\Mod_{R}$ contains $R$.
    \end{theorem}
    \begin{proof}
      Let $\langle M \rangle \subseteq \Mod_{R}$ denote the thick tensor-ideal generated by $M$. To demonstrate the claim, it suffices to show that $R$ is sent to $0$ under the quotient \[\Mod_{R} \to \Mod_{R}/\langle M \rangle\] which is a map of (large) stable $\infty$-categories. Since $M$ is sent to $0$ and $R \xrightarrow{2\cdot} R$ factors through $M$, we have that
      \[
        2 = 0 \in \pi_{0}\hom(\overline{R}, \overline{R})
      \] where $\overline{R} \in \Mod_{R}/\langle M \rangle$ denotes the image of $R$. By the Hopkins-Mahowald theorem \cite{AntolnCamarena2018}, we have that the $\bb{E}_{2}$-algebra $\hom(\overline{R}, \overline{R})$ must be an algebra over $H\bb{F}_{2}$.

      Now recall that every $\cc{C} \in \widehat{\Cat}^{\mm{perf}}_{\infty}$ is cotensored over $\Sp^{\omega}$, and that exact functors of (large) stable $\infty$-categories respect cotensoring. Let $X_{n}$ be any arbitrary type $n + 1$ spectrum. By assumption on $R$ we have that $R^{X_{n}} \simeq 0$ in $\Mod_{R}$, and hence by the previous sentence $\overline{R}^{X_{n}}$ must be $0$ as well. It follows that
      \[
        \hom(\overline{R}, \overline{R}^{X_{n}}) \simeq \hom(\overline{R},\overline{R})^{X_{n}} \simeq 0.
        \] This is only possible if $\hom(\overline{R}, \overline{R}) \simeq 0$; since it is an $H\bb{F}_{2}$-module by above, if it is nontrivial then it must contain $H\bb{F}_{2}$ as a retract. However, $H\bb{F}_{2}^{X_{n}}$ must necessarily be nontrivial. It follows that $\overline{R}$ must itself be $0$ as desired.
      \end{proof}

      Next, we require the following facts.
      
    \begin{fact}\label{fact:thanksrobert}
      $\mathbb{S}_{T(1)}/32$ admits an $\bb{E}_{2}$ structure by \cite[Theorem 1.2]{burklund2022multiplicativestructuresmoorespectra}.
    \end{fact}

    \begin{fact}\label{fact:filteredcol}
      Consider the $\bb{E}_{2}$-algebra map $\bb{S}_{T(1)}/32 \to KU/32$ obtained by tensoring the usual unit map with the $\bb{E}_{2}$-algebra version of $\bb{S}_{T(1)}/32$ from \autoref{fact:thanksrobert}. This may be expressed as a filtered colimit of $\bb{E}_{2}$-algebra maps
      \[
        \bb{S}_{T(1)}/32 \to R_{1} \to R_{2} \to \dotsb \to KU/32 
        \] where each $R_{i}$ is a finite faithful Galois extension of $\bb{S}_{T(1)}/32$.
      \end{fact}

      The rings $R_{i}$ above are explicitly given by the chromatic cyclotomic extensions $\bb{S}_{T(1)}[\omega_{2^{\infty}}^{(1)}]/32$ constructed in \cite{Carmeli2024}. Their construction in fact works telescopically at all heights, and notably does not invoke the telescope conjecture at any point.
      
    \begin{corollary} $\bb{S}_{T(1)}/32$ is in the thick tensor-ideal generated by $L_{T(1)}K(\bb{Q}_{2})/32$.
    \end{corollary}
    \begin{proof}
      \autoref{lem:rezk+surj} and the argument of \autoref{lem:odd+split} jointly imply that the map $\Sigma^{-1}K(\bb{Q}_{2}) \to \bb{S}_{T(1)} \to KU_{\widehat{2}}$ induces
      \[
        \bb{Q}_{2}^{\times} \xrightarrow{2 \mapsto 1} \bb{Z}_{2}^{\times} \xrightarrow{\frac{1}{2}\log} \bb{Z}_{2}
      \] upon passage to $\pi_{0}$. In particular, the image of the map $\pi_{0}\Sigma^{-1}K(\bb{Q}_{2}) \to \pi_{0}KU_{2}/32$ contains the element $2$.

      By \autoref{fact:filteredcol}, we learn that there exists some $i \in \bb{N}$ such that the map $\pi_{0}\Sigma^{-1}K(\bb{Q}_{2}) \to \pi_{0}R_{i}$ contains the element $2$. From \autoref{thm:nilpotence} we learn that the thick tensor-ideal generated by $K(\bb{Q}_{2}) \otimes R_{i}$ contains $R_{i}$, and hence it must also contain $\bb{S}_{T(1)}/32$ since each $R_{i}$ is a finite faithful Galois extension of $\bb{S}_{T(1)}/32$.
    \end{proof}

    \begin{corollary}\label{cor:bous+at+2}
      $\bb{S}_{T(1)}$ is in the limit-closure of the thick tensor-ideal generated by $L_{T(1)}K(\bb{Q}_{2})$.
    \end{corollary}
  
  \section{Telescope at height 1}

  \subsection{Hyperdescent implies telescope}
  
  The following result is due to \cite[Theorem 2.45]{Thomason1985}. In the form needed here, it is a special case of \cite[Theorem 7.14]{Clausen2021}. The latter argument only relies on the norm-residue isomorphism theorem, and does not rely on the telescope conjecture.

  \begin{fact}\label{thm:hyperdescent}
    Let $k$ be a field of finite mod $p$ virtual cohomological dimension. Then the assignment $L \mapsto L_{1}^{f}K(L)$ extends to a hypercomplete sheaf on the \'etale site of $\bb{Q}_{p}$.
  \end{fact}

  We require the following explicit consequence of the above. 

  \begin{corollary}\label{cor:descendingk(q)}
    The following augmented simplicial diagram is a limit diagram:
    \[
      L_{1}^{f}K(\bb{Q}_{p}) \to \cosimplshort{L_{1}^{f}K(\overline{\bb{Q}}_{p})}{L_{1}^{f}K(\overline{\bb{Q}}_{p}\otimes_{\bb{Q}_{p}}\overline{\bb{Q}}_{p})}
      \]
    \end{corollary}
    \begin{proof}
      By \cite[Theorem 6.5.15]{Neukirch2008} $\bb{Q}_{p}$ has mod $p$ cohomological dimension $2$, and hence \autoref{thm:hyperdescent} applies. The claim now follows by combining \cite[Construction 4.6]{Clausen2021} and \cite[Theorem 4.26]{Clausen2021}.
    \end{proof}

    \begin{corollary}\label{cor:ktheorylocal}
      $L_{T(1)}K(\bb{Q}_{p}) \simeq L_{K(1)}K(\bb{Q}_{p})$.
    \end{corollary}
    \begin{proof} 
     Suslin's Rigidity Theorem \cite{Suslin1983} implies that $K(\overline{\bb{Q}}_{p})_{\widehat{p}} \simeq K(\bb{C})_{\widehat{p}} \simeq ku_{\widehat{p}}$ via any embedding $\overline{\bb{Q}}_{p} \hookrightarrow \bb{C}$. In particular, \autoref{cor:descendingk(q)} witnesses $L_{1}^{f}K(\bb{Q}_{p})$ as a limit of $L_{1}^{f}ku_{\widehat{p}} \simeq KU_{\widehat{p}}$-modules, which are all $L_{1}$-local. It follows that $L_{1}^{f}K(\bb{Q}_{p}) \simeq L_{1}K(\bb{Q}_{p})$, which implies the claim.
    \end{proof}

    We now conclude.
    
    \begin{theorem} The telescope conjecture holds at height $1$ and all primes. 
    \end{theorem}
    \begin{proof}
      $\bb{S}_{T(1)}$ is $K(1)$-local by \autoref{cor:ktheorylocal} and \autoref{cor:retract} at odd primes/\autoref{cor:bous+at+2} at the prime $2$.
    \end{proof}

    \subsection{Proof of \texorpdfstring{\autoref{thmalph:surj}}{Theorem B}} Let us first recall the following \tdef{Lichtenbaum-Quillen} property for the $K$-theory of $\bb{Q}_{p}$. In this form, it may be found in \cite{Rosenschon2005} and \cite{Rosenschon2006}, using Rost-Voevodsky's norm-residue isomorphism theorem \cite{Haesemeyer2019}. 

    \begin{fact}\label{thm:lq}
      Let $k$ be a field of characteristic $\neq p$ and virtual cohomological dimension $d$. Then the map
      \[
        K(k)/p \to L_{1}^{f}K(k)/p
        \] is an equivalence on homotopy in degrees $\geq (d-2)$.
    \end{fact}

    \begin{corollary}\label{cor:lqqp}
      The map $K(\bb{Q}_{p})_{\widehat{p}} \to L_{T(1)}K(\bb{Q}_{p})$ induces an equivalence on homotopy in positive degrees.
    \end{corollary}
    \begin{proof}
      By \autoref{thm:lq} we have that \[\fib(K(\bb{Q}_{p})/p \to L_{1}^{f}K(\bb{Q}_{p})/p) \in \Sp_{\leq -1}\] noting that $\bb{Q}_{p}$ has virtual cohomological dimension 2. It follows that the same is true for each of $\fib(K(\bb{Q}_{p})/p^{k} \to L_{1}^{f}K(\bb{Q}_{p})/p^{k})$, since these are formed out of extensions of $\fib(K(\bb{Q}_{p})/p \to L_{1}^{f}K(\bb{Q}_{p})/p)$. Passing to limits, we obtain 
      \[
        \fib(K(\bb{Q}_{p})_{\widehat{p}} \to L_{T(1)}K(\bb{Q}_{p})) \in \Sp_{\leq -1} \] implying that the desired map is an injection on $\pi_{0}$ and an equivalence on $\pi_{i}$ for $i\geq 0$ as desired.
    \end{proof}

    \begin{theorem}\label{thm:mahowald}
      At odd primes, the unit map $\bb{S}_{\widehat{p}} \to L_{T(1)}\bb{S}$ induces a retraction on homotopy in nonnegative degrees.
    \end{theorem}
    \begin{proof}
      Once again considering the diagram
      \[\begin{tikzcd}[ampersand replacement=\&]
	{B^{\infty}\Omega K(\bb{Q}_p)} \& {\mm{gl}_{1}(\bb{S}_p)} \& \\
	{\Sigma^{-1} L_{T(1)}K(\bb{Q}_p)} \& {L_{T(1)}\mm{gl}_{1}(\bb{S}_p)} \& {\bb{S}_{T(1)}}
	\arrow["{B^{\infty}\Omega J_{\bb{Q}_{p}}}", from=1-1, to=1-2]
	\arrow["{L_{T(1)}}"', from=1-1, to=2-1]
	\arrow["{L_{T(1)}}", from=1-2, to=2-2]
	\arrow["{\log_{T(1)}}", from=1-2, to=2-3]
	\arrow[from=2-1, to=2-2]
	\arrow[from=2-2, to=2-3]
\end{tikzcd}\] note that the bottom horizontal composite is a retraction on homotopy by \autoref{cor:retract} and the left vertical arrow is an equivalence on homotopy in all nonnegative degrees by \autoref{cor:lqqp}. It follows that the top composite must also be a retraction on homotopy in nonnegative degrees. However, the induced map $\pi_{\ast}\mm{gl}_{1}(\bb{S}_{\widehat{p}}) \to \pi_{\ast}\bb{S}_{T(1)}$ agrees with the unit map $\pi_{\ast}(\bb{S}_{\widehat{p}}) \to \pi_{\ast}(\bb{S}_{T(1)})$ for $\ast > 0$ by the construction of the logarithm. We also observe that the unit map induces an isomorphism on $\pi_{0}$, since we may use the splitting from the upper composite to show that $\pi_{0}\bb{S}_{T(1)} \simeq \bb{Z}_{p}^{\times}$.
\end{proof}

    \printbibliography

@misc{clausen2025dualitylinearizationpadiclie,
      title={Duality and linearization for p-adic lie groups}, 
      author={Dustin Clausen},
      year={2025},
      eprint={2506.18174},
      archivePrefix={arXiv},
      primaryClass={math.AT},
      url={https://arxiv.org/abs/2506.18174}, 
}

@misc{heyer20246functorformalismssmoothrepresentations,
      title={6-Functor Formalisms and Smooth Representations}, 
      author={Claudius Heyer and Lucas Mann},
      year={2024},
      eprint={2410.13038},
      archivePrefix={arXiv},
      primaryClass={math.CT},
      url={https://arxiv.org/abs/2410.13038}, 
}

@misc{clausen2012padicjhomomorphismsproductformula,
      title={p-adic J-homomorphisms and a product formula}, 
      author={Dustin Clausen},
      year={2012},
      eprint={1110.5851},
      archivePrefix={arXiv},
      primaryClass={math.AT},
      url={https://arxiv.org/abs/1110.5851}, 
}

@article{Rezk2006,
  title = {The units of a ring spectrum and a logarithmic cohomology operation},
  volume = {19},
  ISSN = {0894-0347},
  url = {http://dx.doi.org/10.1090/S0894-0347-06-00521-2},
  DOI = {10.1090/s0894-0347-06-00521-2},
  number = {4},
  journal = {Journal of the American Mathematical Society},
  publisher = {American Mathematical Society (AMS)},
  author = {Rezk,  Charles},
  year = {2006},
  month = Feb,
  pages = {969–1014}
}

@article{Bousfield2000,
  title = {On the telescopic homotopy theory of spaces},
  volume = {353},
  ISSN = {0002-9947},
  url = {http://dx.doi.org/10.1090/S0002-9947-00-02649-0},
  DOI = {10.1090/s0002-9947-00-02649-0},
  number = {6},
  journal = {Transactions of the American Mathematical Society},
  publisher = {American Mathematical Society (AMS)},
  author = {Bousfield,  A.},
  year = {2000},
  month = July,
  pages = {2391–2426}
}

@article{Thomason1985,
  title = {Algebraic $K$-theory and etale cohomology},
  volume = {18},
  ISSN = {1873-2151},
  url = {http://dx.doi.org/10.24033/asens.1495},
  DOI = {10.24033/asens.1495},
  number = {3},
  journal = {Annales scientifiques de l’École normale supérieure},
  publisher = {Societe Mathematique de France},
  author = {Thomason,  R. W.},
  year = {1985},
  pages = {437–552}
}

@article{Clausen2021,
  title = {Hyperdescent and étale K-theory},
  volume = {225},
  ISSN = {1432-1297},
  url = {http://dx.doi.org/10.1007/s00222-021-01043-3},
  DOI = {10.1007/s00222-021-01043-3},
  number = {3},
  journal = {Inventiones mathematicae},
  publisher = {Springer Science and Business Media LLC},
  author = {Clausen,  Dustin and Mathew,  Akhil},
  year = {2021},
  month = 4,
  pages = {981–1076}
}

@book{Neukirch2008,
  title = {Cohomology of Number Fields},
  ISBN = {9783540378891},
  ISSN = {2196-9701},
  url = {http://dx.doi.org/10.1007/978-3-540-37889-1},
  DOI = {10.1007/978-3-540-37889-1},
  journal = {Grundlehren der mathematischen Wissenschaften},
  publisher = {Springer Berlin Heidelberg},
  author = {Neukirch,  J\"{u}rgen and Schmidt,  Alexander and Wingberg,  Kay},
  year = {2008}
}

@article{Suslin1983,
  title = {On the $K$-theory of algebraically closed fields},
  volume = {73},
  ISSN = {1432-1297},
  url = {http://dx.doi.org/10.1007/BF01394024},
  DOI = {10.1007/bf01394024},
  number = {2},
  journal = {Inventiones Mathematicae},
  publisher = {Springer Science and Business Media LLC},
  author = {Suslin,  A.},
  year = {1983},
  month = 6,
  pages = {241–245}
}

@article{Rosenschon2005,
  title = {The homotopy limit problem for two-primary algebraic $K$-theory},
  volume = {44},
  ISSN = {0040-9383},
  url = {http://dx.doi.org/10.1016/j.top.2005.04.004},
  DOI = {10.1016/j.top.2005.04.004},
  number = {6},
  journal = {Topology},
  publisher = {Elsevier BV},
  author = {Rosenschon,  Andreas and Østvær,  Paul Arne},
  year = {2005},
  month = 11,
  pages = {1159–1179}
}

@article{Rosenschon2006,
  title = {Descent for $K$-theories},
  volume = {206},
  ISSN = {0022-4049},
  url = {http://dx.doi.org/10.1016/j.jpaa.2005.06.019},
  DOI = {10.1016/j.jpaa.2005.06.019},
  number = {1-2},
  journal = {Journal of Pure and Applied Algebra},
  publisher = {Elsevier BV},
  author = {Rosenschon,  Andreas and Østvær,  P.A.},
  year = {2006},
  month = 7,
  pages = {141–152}
}

@book{Haesemeyer2019,
  title = {The Norm Residue Theorem in Motivic Cohomology},
  ISBN = {9780691189635},
  url = {http://dx.doi.org/10.23943/princeton/9780691191041.001.0001},
  DOI = {10.23943/princeton/9780691191041.001.0001},
  publisher = {Princeton University Press},
  author = {Haesemeyer,  Christian and Weibel,  Charles A.},
  year = {2019},
  month = 6, 
}

@misc{burklund2023ktheoreticcounterexamplesravenelstelescope,
      title={$K$-theoretic counterexamples to Ravenel's telescope conjecture}, 
      author={Robert Burklund and Jeremy Hahn and Ishan Levy and Tomer M. Schlank},
      year={2023},
      eprint={2310.17459},
      archivePrefix={arXiv},
      primaryClass={math.AT},
      url={https://arxiv.org/abs/2310.17459}, 
}

@article{BenMoshe2024,
  title = {Descent and cyclotomic redshift for chromatically localized algebraic $K$-theory},
  volume = {38},
  ISSN = {0894-0347},
  url = {http://dx.doi.org/10.1090/jams/1052},
  DOI = {10.1090/jams/1052},
  number = {2},
  journal = {Journal of the American Mathematical Society},
  publisher = {American Mathematical Society (AMS)},
  author = {Ben-Moshe,  Shay and Carmeli,  Shachar and Schlank,  Tomer and Yanovski,  Lior},
  year = {2024},
  month = Nov,
  pages = {521–583}
}

@article{Mahowald1981,
  title = {$bo$-resolutions},
  volume = {92},
  ISSN = {0030-8730},
  url = {http://dx.doi.org/10.2140/pjm.1981.92.365},
  DOI = {10.2140/pjm.1981.92.365},
  number = {2},
  journal = {Pacific Journal of Mathematics},
  publisher = {Mathematical Sciences Publishers},
  author = {Mahowald,  Mark},
  year = {1981},
  month = Feb,
  pages = {365–383}
}

@article{Miller1981,
  title = {On relations between Adams spectral sequences,  with an application to the stable homotopy of a Moore space},
  volume = {20},
  ISSN = {0022-4049},
  url = {http://dx.doi.org/10.1016/0022-4049(81)90064-5},
  DOI = {10.1016/0022-4049(81)90064-5},
  number = {3},
  journal = {Journal of Pure and Applied Algebra},
  publisher = {Elsevier BV},
  author = {Miller,  Haynes R.},
  year = {1981},
  month = Mar,
  pages = {287–312}
}

@article{Adams1966,
  title = {On the groups J(X)—IV},
  volume = {5},
  ISSN = {0040-9383},
  url = {http://dx.doi.org/10.1016/0040-9383(66)90004-8},
  DOI = {10.1016/0040-9383(66)90004-8},
  number = {1},
  journal = {Topology},
  publisher = {Elsevier BV},
  author = {Adams,  J.F.},
  year = {1966},
  month = Mar,
  pages = {21–71}
}

@article{Hesselholt2003,
  title = {On the K-theory of local fields},
  volume = {158},
  ISSN = {0003-486X},
  url = {http://dx.doi.org/10.4007/annals.2003.158.1},
  DOI = {10.4007/annals.2003.158.1},
  number = {1},
  journal = {Annals of Mathematics},
  publisher = {Annals of Mathematics},
  author = {Hesselholt,  Lars and Madsen,  Ib},
  year = {2003},
  month = July,
  pages = {1–113}
}

@misc{burklund2022multiplicativestructuresmoorespectra,
      title={Multiplicative structures on Moore spectra}, 
      author={Robert Burklund},
      year={2022},
      eprint={2203.14787},
      archivePrefix={arXiv},
      primaryClass={math.AT},
      url={https://arxiv.org/abs/2203.14787}, 
}

@article{Carmeli2024,
  title = {Chromatic cyclotomic extensions},
  volume = {28},
  ISSN = {1465-3060},
  url = {http://dx.doi.org/10.2140/gt.2024.28.3511},
  DOI = {10.2140/gt.2024.28.3511},
  number = {8},
  journal = {Geometry \& Topology},
  publisher = {Mathematical Sciences Publishers},
  author = {Carmeli,  Shachar and Schlank,  Tomer M and Yanovski,  Lior},
  year = {2024},
  month = Dec,
  pages = {3511–3564}
}

@article{AntolnCamarena2018,
  title = {A simple universal property of Thom ring spectra},
  volume = {12},
  ISSN = {1753-8424},
  url = {http://dx.doi.org/10.1112/topo.12084},
  DOI = {10.1112/topo.12084},
  number = {1},
  journal = {Journal of Topology},
  publisher = {Wiley},
  author = {Antolín‐Camarena,  Omar and Barthel,  Tobias},
  year = {2018},
  month = Oct,
  pages = {56–78}
}
\end{document}